\documentclass[11pt]{article}
\usepackage[margin=1in]{geometry}
\usepackage{amsmath,amsthm,amssymb,booktabs,enumitem}
\usepackage[dvipsnames]{xcolor}
\usepackage[colorlinks=true,linkcolor=blue!50!black,citecolor=blue!50!black,urlcolor=blue!50!black]{hyperref}

\newtheorem{theorem}{Theorem}
\newtheorem{proposition}[theorem]{Proposition}
\newtheorem{lemma}[theorem]{Lemma}
\newtheorem{corollary}[theorem]{Corollary}
\newtheorem{conjecture}[theorem]{Conjecture}
\theoremstyle{definition}
\newtheorem{definition}[theorem]{Definition}
\newtheorem{remark}[theorem]{Remark}
\newtheorem{example}[theorem]{Example}

\newcommand{\Z}{\mathbb{Z}}
\newcommand{\one}{\mathbf{1}}
\newcommand{\Bal}{\mathcal{B}}
\newcommand{\D}{\mathcal{D}}

\title{Unique multiset sums in finite abelian groups:\\ odd order, gluing, and the small cases}
\author{Vadim Genkin\\[2pt] \small Independent researcher, Tallinn, Estonia\\ \small\texttt{vadim.genkin@gmail.com}\quad ORCID 0009-0006-6354-3821}
\date{November 2026}

\begin{document}
\maketitle

\begin{abstract}
Fonollosa called $n$ elements $g_0,\dots,g_{n-1}$ of a finite abelian group $G$ a family with
\emph{unique multiset sums} if the all-ones multiset is the only size-$n$ multiset drawn from them whose
sum equals $g_0+\dots+g_{n-1}$. Such a family turns the permanent of an $n\times n$ matrix into a single
coefficient that a Fourier transform of length $|G|$ extracts exactly, so one wants $|G|$ as small as possible.
Inal proved that $|G|\ge2^{n-1}$, with equality only for $(\Z/2\Z)^{n-1}$. We give another proof: the inequality
follows from a short clique argument, and the characterisation of equality uses Haj\'os's theorem on
factorisations of abelian groups into cyclic subsets. We prove a quotient lemma and a gluing lemma, show that
the powers of two modulo the Mersenne number $2^n-1$ have unique multiset sums, and give a packing argument for
groups of odd order that is sharp for $n=3,4$. By
exhaustive search we determine, for $n\le6$, all abelian groups of order at most $2^n-2^{\lfloor\log_2 n\rfloor}$
that carry such families, and for $n=7$ all abelian groups of order at most $125$ that do: besides
$(\Z/2\Z)^6$ there are exactly nine, eight of them products of copies of $\Z/2\Z$ with a cyclic group, and the
ninth $\Z/4\Z\times\Z/28\Z$, which is not of this form. We also find the $22$ moduli $N$ with
$124\le N\le256$ for which no set of $7$ residues has unique multiset sums. The data suggest three conjectures,
which hold for $n\le7$: groups of odd order need at least $2^n-1$ elements, the second smallest possible order
is $3\cdot2^{n-2}$, and groups with a cyclic Sylow $2$-subgroup need at least $2^n-2^{\lfloor\log_2 n\rfloor}$
elements.
\end{abstract}

\section{Introduction}

Let $G$ be a finite abelian group, written additively, and let $g=(g_0,\dots,g_{n-1})$ be a family of $n$
elements of $G$. A size-$n$ multiset drawn from the family is encoded by a multiplicity vector
$k\in\Z_{\ge0}^n$ with $|k|:=\sum_i k_i=n$; its sum is $k\cdot g:=\sum_i k_ig_i$.

\begin{definition}[Fonollosa \cite{F1,F2}]
The family $g$ has \emph{unique multiset sums} (UMS) if the only $k\in\Z_{\ge0}^n$ with $|k|=n$ and
$k\cdot g=\one\cdot g$ is $k=\one=(1,\dots,1)$. For $G=\Z_N$ a set of residues with this property is called
\emph{valid mod $N$}.
\end{definition}

The motivation is the permanent \cite{Valiant}. If $B=(b_{ij})$ is an $n\times n$ matrix and $g$ has UMS, then
$\operatorname{per}B$ is the coefficient of the group element $\one\cdot g$ in the product
$\prod_i\bigl(\sum_j b_{ij}[g_j]\bigr)$ computed in the group algebra of $G$, and a Fourier transform of length
$|G|$ extracts it exactly \cite{F2}. Glynn's formula \cite{Glynn} is the instance $G=(\Z_2)^{n-1}$, and
Ryser's formula \cite{Ryser} belongs to the same framework \cite{F2}. The cost is governed by $|G|$, which raises
the question of how small $G$ can be.

For cyclic groups Fonollosa \cite{F1} proved that the super-increasing set $\{2^k-1:0\le k\le n-1\}$ is valid
mod $N$ for $N=2^n-2^{\lfloor\log_2 n\rfloor}$ and for no smaller $N$ (with a Lean formalisation), and
conjectured:

\begin{conjecture}[Fonollosa \cite{F1}]\label{conj:F}
For every $n\ge2$, no set of $n$ residues is valid modulo any $N<2^n-2^{\lfloor\log_2 n\rfloor}$.
\end{conjecture}

He certified Conjecture~\ref{conj:F} for $n\le 7$ and supported it by extensive search for $n\le13$. Sitjar
\cite{Sitjar} has since verified it for $n=8,9$ by exhaustive search, Lean proofs for $n\le6$ are given in
\cite{Sun16z,Hamilton}, and Hamilton \cite{Hamilton} has repeated the search over cyclic groups for $n=7,8$.
Among the open problems in \cite[\S8]{F1} are:
\begin{enumerate}[label=(\roman*)]
\item ``Even an exponential lower bound $N_{\min}\ge c^n$ valid for all sets appears to be open.''
\item Since $(\Z_2)^{n-1}$ carries a UMS family of size $n$, no cyclic group is optimal. ``Whether $2^{n-1}$ is
the least order over \emph{all} finite abelian groups for every $n$ --- it is for $n\le6$ by exhaustive search ---
is open.'' The answer is affirmative within elementary abelian $2$-groups \cite[Prop.~2]{F1}, and the
partial-derivative method gives $|G|\ge\binom{2n}{n}/2^n\sim2^n/\sqrt{\pi n}$ for all abelian groups
\cite[Cor.~1]{F2}.
\end{enumerate}

\paragraph{Results.} Question (ii) was answered affirmatively by Inal \cite{Inal}, with a Lean formalisation,
while this work was in progress, and Levinstein \cite{Levinstein} has since given another elementary proof, also
formalised in Lean. We give a further, independent proof.

\begin{theorem}[Inal \cite{Inal}; independent proof below]\label{thm:main}
If a finite abelian group $G$ carries a family of $n\ge1$ elements with unique multiset sums, then
$|G|\ge2^{n-1}$. Equality holds if and only if $G\cong(\Z_2)^{n-1}$ and $\{g_i-g_0:1\le i\le n-1\}$ is a basis of
$G$ over $\mathbb F_2$.
\end{theorem}

\begin{corollary}\label{cor:cyclic}
For $n\ge3$, every set of $n$ residues that is valid mod $N$ satisfies $N\ge2^{n-1}+1$.
\end{corollary}

Stronger bounds for cyclic groups are now known: $N\ge2^{n-1}+\lceil n/\gcd(2,N)\rceil-1$ \cite{Levinstein},
$N\ge2^{n-1}+\max\bigl(2n-2,\lceil(2^{n-1}-1)/(n-1)\rceil\bigr)$ for $n\ge5$ \cite{Sitjar}, and
$N\ge2^{n-1}+2^{n-1}/\bigl(72(n-1)\sqrt{(n-1)\ln n}\bigr)$, which also holds for groups of odd order \cite{Sun16z}.
A later version \cite{Hsieh} of \cite{Sun16z} improves this to $|G|\ge2^{n-1}+2^{n-1}/\bigl(16\sqrt{n-1}\bigr)$ for
every finite abelian group $G$ that is not an elementary abelian $2$-group.

Our proof of the inequality is a clique argument of a few lines (Section~\ref{sec:bound}). It improves
$\binom{2n}{n}/2^n$ by a factor of about $\sqrt{\pi n}/2$ and is exact over all abelian groups. Our
characterisation of equality (Section~\ref{sec:hajos}) rests on Haj\'os's theorem
\cite{Hajos,SteinSzabo,SzaboSands}, the group-theoretic form of Minkowski's conjecture on lattice tilings by
cubes. Inal's argument for equality is more elementary. In Section~\ref{sec:tools} we prove a
\emph{quotient lemma} (an element of order $2$ among the differences lets one pass to a smaller group and a smaller
family; an iterated form was found independently in \cite{Sun16z}) and a \emph{gluing lemma} (UMS families of
sizes $n_1,n_2$ in $G_1,G_2$ combine to one of size $n_1+n_2-1$ in $G_1\times G_2$). Section~\ref{sec:odd} treats
groups of odd order, where doubling is injective: we prove the sharp bounds $|G|\ge7$ and $|G|\ge15$ for $n=3,4$
and the bounds $|G|\ge25$ and $|G|\ge42$ for $n=5,6$ by a packing argument (for groups of odd order the bound of
\cite{Sun16z} quoted after Theorem~\ref{thm:odd} gives the same values for $n\le5$ and $43$ for $n=6$), and we
show that the powers of two have UMS modulo $2^n-1$. Section~\ref{sec:computations} reports an exhaustive determination, for $n\le6$, of all abelian groups
of order at most $2^n-2^{\lfloor\log_2 n\rfloor}$ carrying UMS families. Section~\ref{sec:n7} extends it to $n=7$
and all groups of order at most $125$, and finds a new phenomenon: $\Z_4\times\Z_{28}$ carries a UMS family of
size $7$, although it is not one of the products of copies of $\Z_2$ with a cyclic group that account for all
smaller cases. Section~\ref{sec:conj} formulates conjectures suggested by these data.

\section{Reformulation}\label{sec:reform}

Write $A_{n-1}=\{c\in\Z^n:\sum_ic_i=0\}$. Call $c\in A_{n-1}\setminus\{0\}$ \emph{balanced} if $c_i\ge-1$ for all
$i$; let $\Bal_n$ be the set of balanced vectors, and
\[
\D_n=\{0\}\cup\Bal_n\cup(-\Bal_n)=\{c\in A_{n-1}:\ \min_i c_i\ge-1\ \text{ or }\ \max_ic_i\le1\}.
\]
The substitution $k=\one+c$ gives at once:

\begin{lemma}\label{lem:reform}
The family $g$ has UMS if and only if $c\cdot g\ne0$ for every $c\in\Bal_n$, i.e.\ if and only if the
homomorphism $\varphi_g:A_{n-1}\to G$, $c\mapsto c\cdot g$, satisfies $\ker\varphi_g\cap\D_n=\{0\}$.
\end{lemma}

Since $\sum_ic_i=0$ on $A_{n-1}$, the property is invariant under translations $g\mapsto g+t\one$ and under
automorphisms of $G$; we may assume $g_0=0$ whenever convenient. Taking $c=e_i-e_j$ shows that the $g_i$ are
distinct. The property is \emph{hereditary}: a balanced vector supported on a subfamily is balanced for the whole
family, so every subfamily of a UMS family has UMS.

\section{The lower bound}\label{sec:bound}

\begin{lemma}[clique lemma]\label{lem:clique}
Let $P\subseteq A_{n-1}$ satisfy $P-P\subseteq\D_n$. If $g$ has UMS then $\varphi_g$ is injective on $P$; in
particular $|G|\ge|P|$.
\end{lemma}

\begin{proof}
For $p\ne p'$ in $P$ we have $p-p'\in\D_n\setminus\{0\}=\Bal_n\cup(-\Bal_n)$, so
$\varphi_g(p)-\varphi_g(p')=\varphi_g(p-p')\ne0$ by Lemma~\ref{lem:reform}.
\end{proof}

\begin{proof}[Proof of the inequality in Theorem~\ref{thm:main}]
Let $P=\{c\in A_{n-1}: c_1,\dots,c_{n-1}\in\{0,1\}\}$; thus $c_0=-(c_1+\dots+c_{n-1})$ and $|P|=2^{n-1}$. For
$p,p'\in P$ the difference $d=p-p'$ has $d_i\in\{-1,0,1\}$ for $i\ge1$. If $d_0\ge0$ then $\min_id_i\ge-1$, and if
$d_0\le0$ then $\max_id_i\le1$; either way $d\in\D_n$. Lemma~\ref{lem:clique} gives $|G|\ge2^{n-1}$.
\end{proof}

In words: \emph{the $2^{n-1}$ subset sums of the differences $g_1-g_0,\dots,g_{n-1}-g_0$ are pairwise distinct.}
The bound is attained: for $G=(\Z_2)^{n-1}$, $g_0=0$ and $g_i=e_i$, a vector $c\in\Bal_n$ with $c\cdot g=0$ has
$c_1,\dots,c_{n-1}$ even, hence non-negative; then $c_0=-\sum_{i\ge1}c_i$ is even, non-positive and $\ge-1$, so
$c_0=0$ and $c=0$, a contradiction.

\begin{remark}\label{rem:cliquemax}
Applied to $(\Z_2)^{n-1}$, Lemma~\ref{lem:clique} shows that every $P$ with $P-P\subseteq\D_n$ has
$|P|\le2^{n-1}$. Better bounds for special classes of groups must therefore use more than $\D_n$; see
Section~\ref{sec:odd}.
\end{remark}

\section{Equality: Haj\'os's theorem}\label{sec:hajos}

A subset of $G$ of the form $\{0,h,2h,\dots,(k-1)h\}$ with $k\ge2$ distinct elements is a \emph{cyclic subset}.
A \emph{factorisation} $G=A_1\oplus\dots\oplus A_m$ means that every element of $G$ is uniquely a sum
$a_1+\dots+a_m$ with $a_i\in A_i$.

\begin{theorem}[Haj\'os \cite{Hajos}; see \cite{SteinSzabo,SzaboSands}]\label{thm:hajos}
If a finite abelian group is factored as a sum of cyclic subsets, then at least one of the factors is a subgroup.
\end{theorem}

\begin{proof}[Proof of the equality case of Theorem~\ref{thm:main}]
The ``if'' direction was shown in Section~\ref{sec:bound}, since every basis is the image of the standard one
under an automorphism. Conversely let $|G|=2^{n-1}$, let $g$ have UMS, and put $b_i=g_i-g_0$ ($1\le i\le n-1$).
The $2^{n-1}$ sums $\sum_{i\in S}b_i$, $S\subseteq[n-1]$, are distinct (Section~\ref{sec:bound}) and hence
exhaust $G$:
\[
G=\{0,b_1\}\oplus\{0,b_2\}\oplus\dots\oplus\{0,b_{n-1}\},
\]
a factorisation into two-element cyclic subsets. We construct an ordering $i_1,\dots,i_{n-1}$ of $[n-1]$ such that
each $H_t=\{0,b_{i_1}\}\oplus\dots\oplus\{0,b_{i_t}\}$ is a subgroup. Suppose $H_{t-1}$ is a subgroup
($H_0=\{0\}$). The images of the remaining sets $\{0,b_j\}$ factor $G/H_{t-1}$: they cover it because together
with $H_{t-1}$ they cover $G$, and representations are unique because a congruence
$\sum_j\varepsilon_jb_j\equiv\sum_j\varepsilon'_jb_j\pmod{H_{t-1}}$ is an equality between two sums of the
factorisation of $G$, forcing $\varepsilon=\varepsilon'$. Each image $\{\bar0,\bar b_j\}$ has two elements, for
$b_j\in H_{t-1}$ would again contradict uniqueness. By Theorem~\ref{thm:hajos} some image is a subgroup: there is
$i_t$ with $2b_{i_t}\in H_{t-1}$, and then $H_t=H_{t-1}\cup(b_{i_t}+H_{t-1})$ is a subgroup.

Now $2b_{i_t}\in H_{t-1}$ means $2b_{i_t}=\sum_{s\in U}b_{i_s}$ for some $U\subseteq\{1,\dots,t-1\}$. Suppose
$U\ne\emptyset$ and put
\[
c=2e_{i_t}-\sum_{s\in U}e_{i_s}+(|U|-2)\,e_0\in A_{n-1}.
\]
Its entries are $2$, $-1$ (on $U$) and $|U|-2\ge-1$, so $c\in\Bal_n$, while
$c\cdot g=2b_{i_t}-\sum_{s\in U}b_{i_s}=0$ (as $\sum_ic_i=0$ we may replace $g_0$ by $0$ and $g_i$ by $b_i$),
contradicting UMS. Hence $U=\emptyset$, i.e.\ $2b_{i_t}=0$, for every $t$. All $b_i$ have order $2$, the
factorisation reads $G=\langle b_1\rangle\oplus\dots\oplus\langle b_{n-1}\rangle\cong(\Z_2)^{n-1}$, and
$\{b_i\}$ is a basis.
\end{proof}

\begin{proof}[Proof of Corollary~\ref{cor:cyclic}]
For $n\ge3$ the cyclic group of order $2^{n-1}$ is not elementary abelian, so a valid modulus $N$ satisfies
$N\ge2^{n-1}$ and $N\ne2^{n-1}$.
\end{proof}

Theorem~\ref{thm:main} also answers, over all abelian groups, the analogue of Fonollosa's question on the
uniqueness of minimal configurations \cite[\S8]{F1}: a UMS family of minimum order is unique up to translation and
automorphisms of the group.

\section{Two structural lemmas}\label{sec:tools}

\begin{lemma}[quotient lemma]\label{lem:quotient}
Let $g=(g_0,\dots,g_{n-1})$ have UMS in $G$, and suppose $h=g_j-g_i$ has order $2$ for some $i\ne j$. Then the
images of $(g_k)_{k\ne j}$ in $G/\langle h\rangle$ form a family of $n-1$ elements with UMS.
\end{lemma}

\begin{proof}
Relabel so that $i=0$ and $j=n-1$, and translate so that $g_0=0$; thus $g_{n-1}=h$ and $2h=0$. Let
$c'\in\Bal_{n-1}$ (indices $0,\dots,n-2$) be such that $c'\cdot(g_0,\dots,g_{n-2})\in\langle h\rangle=\{0,h\}$.
If this value is $0$, then $(c',0)\in\Bal_n$ contradicts UMS. If it is $h$, put
$c=(c'_0+1,c'_1,\dots,c'_{n-2},-1)$. Then $c\in A_{n-1}$, all entries are $\ge-1$ and $c\ne0$, so $c\in\Bal_n$;
and $c\cdot g=h+g_0-g_{n-1}=0$, again a contradiction.
\end{proof}

Iterating Lemma~\ref{lem:quotient} until no difference has order $2$ yields a subgroup $V$ of order $2^{n-t}$ and a
UMS family of size $t$ in $G/V$ none of whose differences has order $2$. This iterated form was found
independently by Sun16z \cite{Sun16z}, who combined it with a bound for such families (see the remark after
Theorem~\ref{thm:odd}) to show that $|G|\ge\min\bigl(3\cdot2^{n-2},\,2^{n-1}+2(n-1)\bigr)$ for $n\ge3$ unless
$G\cong(\Z_2)^{n-1}$.

\begin{lemma}[gluing lemma]\label{lem:glue}
Let $(g_0,\dots,g_{n_1-1})$ have UMS in $G_1$ and $(h_0,\dots,h_{n_2-1})$ have UMS in $G_2$. Then the family
\[
(g_0,h_0),(g_1,h_0),\dots,(g_{n_1-1},h_0),(g_0,h_1),\dots,(g_0,h_{n_2-1})
\]
of $n_1+n_2-1$ elements of $G_1\times G_2$ has UMS.
\end{lemma}

\begin{proof}
Translate so that $g_0=0$ and $h_0=0$. A balanced vector for the glued family is $c=(c_0,u,v)$ with
$u\in\Z^{n_1-1}$, $v\in\Z^{n_2-1}$, all entries $\ge-1$ and $c_0=-\sum u-\sum v\ge-1$; its value is
$\bigl(u\cdot(g_1,\dots,g_{n_1-1}),\,v\cdot(h_1,\dots,h_{n_2-1})\bigr)$. Suppose both coordinates vanish. If
$u\ne0$, the vector $(-\sum u,u)\in A_{n_1-1}$ has value $0$ in $G_1$ and all entries of $u$ are $\ge-1$; by UMS
it is not balanced, which forces $-\sum u<-1$, i.e.\ $\sum u\ge2$. Likewise $v\ne0$ forces $\sum v\ge2$. Since
$\sum u+\sum v=-c_0\le1$, we get $u=v=0$, hence $c=0$, a contradiction.
\end{proof}

\begin{example}\label{ex:glue}
$\Z_2$ carries the UMS family $(0,1)$ of size $2$. Gluing it $r$ times onto a cyclic super-increasing family of
size $n-r$ gives UMS families of size $n$ in $(\Z_2)^r\times\Z_N$ whenever $\{2^k-1:0\le k<n-r\}$ is valid mod
$N$, for instance in $(\Z_2)^{r}\times\Z_{f(n-r)}$, where $f(m):=2^m-2^{\lfloor\log_2m\rfloor}$, a group of order
$2^r f(n-r)$. Gluing cyclic examples with coprime moduli gives cyclic examples, since
$\Z_{N_1}\times\Z_{N_2}\cong\Z_{N_1N_2}$.
\end{example}

\begin{remark}\label{rem:quot}
By the quotient lemma, if a set valid mod an even $N$ has two elements differing by $N/2$, then some $n-1$ of its
elements are valid mod $N/2$. This happens for the super-increasing set:
$(2^{n-1}-1)-(2^{m-1}-1)=N/2$ for $N=2^n-2^m$, $m=\lfloor\log_2 n\rfloor\ge1$; and $N/2=f(n-1)$ exactly when $n$
is a power of two.
\end{remark}

\section{Groups of odd order}\label{sec:odd}

If $|G|$ is odd, multiplication by $2$ is an automorphism of $G$, so $2^jz\in\ker\varphi_g$ implies
$z\in\ker\varphi_g$. Let $\D_n^{(2)}=\bigcup_{j\ge0}2^j\D_n$.

\begin{lemma}\label{lem:oddclique}
Let $|G|$ be odd and let $P\subseteq A_{n-1}$ satisfy $P-P\subseteq\D_n^{(2)}$. If $g$ has UMS in $G$, then
$\varphi_g$ is injective on $P$, so $|G|\ge|P|$.
\end{lemma}

\begin{proof}
If $p\ne p'$ then $p-p'=2^jz$ with $z\in\D_n\setminus\{0\}$; $\varphi_g(z)\ne0$ by Lemma~\ref{lem:reform}, and
$\varphi_g(p-p')=2^j\varphi_g(z)\ne0$ because $|G|$ is odd.
\end{proof}

\begin{proposition}\label{prop:mersenne}
For $n\ge1$ the powers of two $(1,2,4,\dots,2^{n-1})$ have UMS in $\Z_{2^n-1}$. Equivalently, the
super-increasing set $\{2^k-1\}$ is valid mod $2^n-1$.
\end{proposition}

\begin{proof}
For $n=1$ the statement is trivial ($\Z_1$ is the trivial group and $k=(1)$ is forced), so let $n\ge2$. Let
$k\in\Z_{\ge0}^n$ with $|k|=n$ and $\sum_ik_i2^i\equiv\sum_i2^i\equiv0\pmod{2^n-1}$, positions being indexed by
$\Z/n\Z$. A \emph{carry} replaces $(k_i,k_{i+1})$ by $(k_i-2,k_{i+1}+1)$ when $k_i\ge2$. Since
$2\cdot2^{n-1}\equiv2^0$, carries preserve $\sum_ik_i2^i$ modulo $2^n-1$; each lowers $|k|$ by one, so after
finitely many carries we reach some $\kappa\in\{0,1\}^n$. A carry always leaves a positive entry and $k\ne0$, so
$\kappa\ne0$. Then $\sum_i\kappa_i2^i\in[1,2^n-1]$ is divisible by $2^n-1$, so $\kappa=\one$; as
$|\kappa|=n=|k|$, no carry occurred and $k=\one$. The second statement follows by translating by $-1$.
\end{proof}

(The same conclusion follows from Fonollosa's proof of \cite[Theorem~A]{F1}, whose argument works verbatim for every
modulus $2^n-2^t$ with $0\le t\le\lfloor\log_2n\rfloor$.)

\begin{theorem}\label{thm:odd}
Let $|G|$ be odd and suppose $G$ carries a UMS family of size $n$. Then $|G|\ge7$ if $n=3$, $|G|\ge15$ if $n=4$,
$|G|\ge25$ if $n=5$, and $|G|\ge42$ if $n=6$. The first two bounds are attained by $\Z_7$ and $\Z_{15}$.
\end{theorem}

\begin{proof}
By Lemma~\ref{lem:oddclique} it suffices to exhibit sets $P\subseteq A_{n-1}$ with $P-P\subseteq\D_n^{(2)}$; we
use that $\D_n$ contains every vector of $A_{n-1}$ with entries in $\{-1,0,1\}$, every vector whose only entry
below $-1$ is a single $-2$ with all other entries $\le1$, and every vector whose only entry above $1$ is a single
$2$ or $3$ with all other entries $\ge-1$.

\emph{$n=3$.} Let $P_3=\{0\}\cup\{e_i-e_j:i\ne j\}$ (7 points). Each root lies in $\D_3$. Two distinct roots are
either opposite, with difference $2(e_i-e_j)\in2\D_3$, or share exactly one index, with difference $e_i-e_k$,
$e_i-2e_j+e_k$ or $2e_i-e_j-e_k$, all in $\D_3$.

\emph{$n=4$.} Let $u_i=4e_i-\one=(3,-1,-1,-1)$ up to position, and $w_S=\one_S-\one_{S^c}=2\one_S-\one$ for
$|S|=2$. Put $P_4=\{0\}\cup\{\pm u_i\}\cup\{w_S\}$ ($1+8+6=15$ points). The vectors $\pm u_i$ and $w_S$ lie in
$\D_4$. Moreover $u_i-u_j=4(e_i-e_j)$; $u_i+u_i=2u_i$; for $i\ne j$, $u_i+u_j=2(e_i+e_j-e_k-e_l)$ with
$\{k,l\}=\{i,j\}^c$; $w_S-w_T=2(\one_S-\one_T)$; $u_i-w_S=2(2e_i-\one_S)$, where $2e_i-\one_S$ is $e_i-e_j$ if
$S=\{i,j\}$ and has entries $(2,-1,-1,0)$ if $i\notin S$; and $-u_i-w_S=2(\one-2e_i-\one_S)$, where
$\one-2e_i-\one_S$ has entries $(-2,0,1,1)$ if $i\in S$ and $(-1,0,0,1)$ if $i\notin S$. All these lie in
$\D_4\cup2\D_4\cup4\D_4$.

\emph{$n=5,6$.} A SAT search produced the $25$-point set and a CP-SAT search the $42$-point set listed in
Appendix~\ref{app:P5}; all pairwise differences were checked by an independent script to lie in $\D_5^{(2)}$
and $\D_6^{(2)}$, respectively.

Sharpness for $n=3,4$ is Proposition~\ref{prop:mersenne}.
\end{proof}

Sun16z \cite{Sun16z} proved, with a Lean formalisation, that a UMS family of size $n\ge4$ none of whose
differences has order $2$ requires $|G|\ge2^{n-1}+2(n-1)$, and $|G|\ge7$ for $n=3$. This applies to every group of
odd order, and since $|G|$ is then odd it gives $|G|\ge7$, $15$, $25$ and $43$ for $n=3,\dots,6$. So the bounds of
Theorem~\ref{thm:odd} also follow from \cite{Sun16z} for $n\le5$, and are improved there for $n=6$; the packing
argument above is independent of theirs.

A SAT computation shows that no $26$-point set $P\ni0$ with $P-P\subseteq\D_5^{(2)}$ fits in the box $[-4,4]^5$,
and CP-SAT shows that $42$ is optimal for $n=6$ among sets $P\ni0$ inside $[-2,2]^6$. We do not know whether
larger boxes allow larger sets; within these boxes the packing bounds stay well below the values $31$ and $63$
that the data suggest (Section~\ref{sec:computations}), and the ratio of the packing bound to $2^{n-1}$ (namely
$1.75$, $1.875$, $1.56$, $1.31$ for $n=3,\dots,6$) decreases.

\section{Computations}\label{sec:computations}

\paragraph{Method.} By translation we fix $g_0=0$ and search for $b_1<\dots<b_{n-1}$ in a fixed ordering of
$G\setminus\{0\}$ by depth-first backtracking. By heredity it suffices, when $b_m$ is appended, to test the
balanced vectors whose coordinate at $b_m$ is non-zero; writing them as $y\in\Z^m$ with all $y_i\ge-1$ and
$\sum y_i\le1$ (the coordinate at $g_0$ is $-\sum y_i\ge-1$), a partial family survives only if $y\cdot b\ne0$
for all of them. The search is exhaustive, with no symmetry breaking beyond translation and ordering, and was run
for every abelian group $\Z_{d_1}\times\dots\times\Z_{d_r}$ ($d_1\mid\dots\mid d_r$) of each order in the stated
ranges. A plain-Python reimplementation reproduced the results for $n\le5$, and the cyclic results agree with
those reported in \cite{F1}. The search code and an independent pure-Python script verifying the certificates
and constructions of Sections~\ref{sec:odd} and~\ref{sec:computations} (the sets of Appendix~\ref{app:P5},
Proposition~\ref{prop:mersenne} for $n\le10$, and the gluing constructions behind the rows $n\le6$ of
Table~\ref{tab:groups}) are provided as ancillary files. The two programs used for $n=7$
(Section~\ref{sec:n7}), with their own checks, also reproduce Table~\ref{tab:groups} and Observation~(c) for
$n\le6$.

\begin{table}[ht]
\centering
\begin{tabular}{@{}cll@{}}
\toprule
$n$ & order & abelian groups carrying a UMS family of size $n$ \\
\midrule
3 & 4 & $\Z_2^2$ \\
  & 6 & $\Z_6$ \\
4 & 8 & $\Z_2^3$ \\
  & 12 & $\Z_2\times\Z_6$, $\Z_{12}$ \\
5 & 16 & $\Z_2^4$ \\
  & 24 & $\Z_2^2\times\Z_6$, $\Z_2\times\Z_{12}$ \\
  & 28 & $\Z_2\times\Z_{14}$, $\Z_{28}$ \\
6 & 32 & $\Z_2^5$ \\
  & 48 & $\Z_2^3\times\Z_6$, $\Z_2^2\times\Z_{12}$ \\
  & 56 & $\Z_2^2\times\Z_{14}$, $\Z_2\times\Z_{28}$ \\
  & 60 & $\Z_2\times\Z_{30}$, $\Z_{60}$ \\
7 & 64 & $\Z_2^6$ \\
  & 96 & $\Z_2^4\times\Z_6$, $\Z_2^3\times\Z_{12}$ \\
  & 112 & $\Z_2^3\times\Z_{14}$, $\Z_2^2\times\Z_{28}$, $\Z_4\times\Z_{28}$ \\
  & 120 & $\Z_2^2\times\Z_{30}$, $\Z_2\times\Z_{60}$ \\
  & 124 & $\Z_2\times\Z_{62}$, $\Z_{124}$ \\
\bottomrule
\end{tabular}
\caption{All abelian groups $G$ with $2^{n-1}\le|G|\le2^n-2^{\lfloor\log_2n\rfloor}$ that carry a UMS family of
size $n$, for $3\le n\le7$. For every other order in this range no abelian group carries such a family. The row
$n=7$ is part of Theorem~\ref{thm:n7}.}
\label{tab:groups}
\end{table}

\paragraph{Observations.}
\begin{enumerate}[label=(\alph*)]
\item For $3\le n\le6$, every group in Table~\ref{tab:groups} arises from the gluing lemma, applied to copies of
$\Z_2$ (with $n=2$) and one cyclic group $\Z_{2^k-2^t}$, $0\le t\le\lfloor\log_2k\rfloor$, carrying the
super-increasing family of size $k$; its order is $2^n-2^{r+t}$ with $r=n-k$. For example $\Z_2^3\times\Z_6$
glues $\Z_2^3$ ($n=4$) with $\Z_6$ ($n=3$), and $\Z_2\times\Z_{30}$ glues $\Z_2$ with $\Z_{30}=\Z_{2^5-2}$
($n=5$). For $n=7$ this holds for every group in the table except $\Z_4\times\Z_{28}$
(Proposition~\ref{prop:notglue}).
\item For each $3\le n\le7$, the two smallest possible orders are $2^{n-1}$ and $3\cdot2^{n-2}$.
\item Among cyclic groups, the valid moduli $N$ with $f(n)\le N\le2^{n+1}$ are all such $N$ except $13$
($n=4$), $29,33$ ($n=5$), $61,65,66,67,69,71,73$ ($n=6$) and the $22$ moduli of Theorem~\ref{thm:moduli}
($n=7$). The least odd valid modulus is $2^n-1$, namely $7,15,31,63,127$ for $n=3,\dots,7$, and for $n\le7$ no
group of odd order below $2^n-1$ carries a UMS family of size $n$.
\end{enumerate}

\section{The case $n=7$}\label{sec:n7}

For $n=7$ the row of Table~\ref{tab:groups} covers the orders $64$ to $f(7)=124$. We extend the search to the
order $125$, the largest odd order below $2^7-1=127$, so that the conjectures of Section~\ref{sec:conj} are
decided at $n=7$. In this range it was known that no set of $7$ residues is valid mod $N<124$
\cite[\S7]{F1}, and besides $\Z_2^6$ the gluing lemma gives UMS families of size $7$ in the eight groups
$\Z_2^r\times\Z_{2^k-2^t}$ of order $96$ to $124$ listed in Observation~(a) (Example~\ref{ex:glue} and the
remark after Proposition~\ref{prop:mersenne}). The bound of \cite{Sun16z} quoted after Lemma~\ref{lem:quotient}
excludes the orders $65$ to $75$.

\begin{theorem}\label{thm:n7}
An abelian group of order at most $125$ carries a UMS family of size $7$ if and only if it is one of the
following ten groups:
\begin{itemize}
\item $\Z_2^6$, of order $64$;
\item $\Z_2^4\times\Z_6$ and $\Z_2^3\times\Z_{12}$, of order $96$;
\item $\Z_2^3\times\Z_{14}$, $\Z_2^2\times\Z_{28}$ and $\Z_4\times\Z_{28}$, of order $112$;
\item $\Z_2^2\times\Z_{30}$ and $\Z_2\times\Z_{60}$, of order $120$;
\item $\Z_2\times\Z_{62}$ and $\Z_{124}$, of order $124$.
\end{itemize}
\end{theorem}

\begin{theorem}\label{thm:moduli}
Let $124\le N\le256$. No set of $7$ residues is valid mod $N$ if and only if $N$ is one of the $22$ moduli
\[
125,\ 129\text{--}139,\ 141,\ 142,\ 143,\ 145,\ 146,\ 147,\ 149,\ 151,\ 153,\ 165,
\]
where $129$--$139$ stands for the eleven integers from $129$ to $139$.
\end{theorem}

\begin{corollary}\label{cor:n7}
For $n=7$, Conjectures~\ref{conj:odd}, \ref{conj:gap} and~\ref{conj:sylow} below hold, and the least odd valid
modulus is $127$.
\end{corollary}

\begin{proof}
Every odd order below $127$ is at most $125$, and none of the ten groups of Theorem~\ref{thm:n7} has odd order,
while $\Z_{127}$ carries the powers of two by Proposition~\ref{prop:mersenne}. This gives
Conjecture~\ref{conj:odd} for $n=7$ and, with the cyclic case, the least odd valid modulus. Every group of
Theorem~\ref{thm:n7} other than $\Z_2^6$ has order at least $96=3\cdot2^5$, which is Conjecture~\ref{conj:gap}.
The Sylow $2$-subgroups of the ten groups, in the order listed, are $\Z_2^6$, $\Z_2^5$, $\Z_2^3\times\Z_4$,
$\Z_2^4$, $\Z_2^2\times\Z_4$, $\Z_4^2$, $\Z_2^3$, $\Z_2\times\Z_4$, $\Z_2^2$ and $\Z_4$. Only the last, that of
$\Z_{124}$, is cyclic, so a group with cyclic Sylow $2$-subgroup that carries a UMS family of size $7$ has order at
least $124=f(7)$, which is Conjecture~\ref{conj:sylow}.
\end{proof}

\subsection{A family that is not glued}
For $\Z_4\times\Z_{28}$ the search found the family
\begin{equation}\label{eq:newfamily}
(0,0),\ (0,1),\ (0,3),\ (0,7),\ (0,15),\ (1,0),\ (2,1),
\end{equation}
with elements written as $(x\bmod4,\,y\bmod28)$. It is an instance of the following construction, which extends
a family of a group $H$ by two elements whose $\Z_4$-coordinates are $1$ and $2$.

\begin{lemma}[lifting lemma]\label{lem:lift}
Let $H$ be an abelian group, $m\ge2$ and $h=(h_0,\dots,h_{m-1})\in H^m$. The family
\[
g=\bigl((0,h_0),(0,h_1),\dots,(0,h_{m-1}),(1,h_0),(2,h_1)\bigr)
\]
of size $m+2$ in $\Z_4\times H$ has UMS if and only if
\begin{enumerate}[label=(\roman*)]
\item $h$ has UMS in $H$, and
\item there is no $d\in\Z^m$ with $d_0\ge1$, $d_1=-2$, $d_i\ge-1$ for $i\ge2$, $\sum_id_i=0$ and $d\cdot h=0$.
\end{enumerate}
\end{lemma}

\begin{proof}
Write $c=(c_0,\dots,c_{m-1},a,b)\in\Z^{m+2}$, where $a$ and $b$ are the coefficients of $(1,h_0)$ and $(2,h_1)$,
and put $d=(c_0+a,\,c_1+b,\,c_2,\dots,c_{m-1})$. Then $\sum_id_i=\sum_ic_i+a+b$ and
$c\cdot g=\bigl(a+2b\bmod4,\ d\cdot h\bigr)$. Let $c$ be balanced with $c\cdot g=0$. Then $a$ is even, so
$a\ge0$; moreover $d\cdot h=0$ and $\sum_id_i=0$.

If $b\ge0$, every entry of $d$ is at least $-1$, so $d$ is balanced, contradicting~(i), or $d=0$. In the latter
case $c_0=-a$ and $c_1=-b$; since $a\ge0$ is even and $c_0\ge-1$ we get $a=0$, then $b$ is even, so $b=0$ in the
same way, and $c=0$, which is not balanced. If $b=-1$, then $a\equiv2\pmod4$, so $a\ge2$ and $d_0\ge1$. If
$c_1\ge0$ then $d_1\ge-1$ and $d$ is balanced, contradicting~(i); if $c_1=-1$ then $d_1=-2$ and $d$ is excluded
by~(ii). Hence (i) and (ii) imply that $g$ has UMS.

Conversely, a balanced $d'\in\Z^m$ with $d'\cdot h=0$ gives the balanced vector $(d',0,0)$ with value $0$, and a
vector $d$ as excluded in~(ii) gives the balanced vector $c$ with $a=2$, $b=-1$, $c_0=d_0-2$, $c_1=-1$ and
$c_i=d_i$ for $i\ge2$, whose value is $(0,d\cdot h)=0$.
\end{proof}

\begin{proposition}\label{prop:newfamily}
The family~\eqref{eq:newfamily} has UMS in $\Z_4\times\Z_{28}\cong\Z_4^2\times\Z_7$.
\end{proposition}

\begin{proof}
It is the family of Lemma~\ref{lem:lift} with $H=\Z_{28}$ and $h=(0,1,3,7,15)$. Condition~(i) holds because
$\{0,1,3,7,15\}$ is valid mod $f(5)=28$ \cite[Theorem~A]{F1}. For~(ii), let $d=(d_0,-2,u,v,w)$ with
$u,v,w\ge-1$, $d_0\ge1$ and $d_0-2+u+v+w=0$, and put $s=u+v+w$, so that $-3\le s\le1$. Then
$d\cdot h=-2+3u+7v+15w=-2+3s+4(v+3w)$. If this is divisible by $28$, then $3s\equiv2\pmod4$, so $s=-2$; two of
$u,v,w$ equal $-1$ and the third is $0$, and $d\cdot h\in\{-12,-20,-24\}$, none of which is divisible by $28$.
\end{proof}

\begin{proposition}\label{prop:notglue}
\begin{enumerate}[label=(\alph*)]
\item $\Z_4\times\Z_{28}$ is not isomorphic to $\Z_2^r\times\Z_M$ for any $r\ge0$ and $M\ge1$.
\item No UMS family of size $7$ in $\Z_4\times\Z_{28}$ arises from the gluing lemma applied to a decomposition
into two nontrivial factors, once or repeatedly.
\end{enumerate}
\end{proposition}

\begin{proof}
(a) The Sylow $2$-subgroup of $\Z_4\times\Z_{28}$ is $\Z_4^2$, with two elementary divisors equal to $4$; that of
$\Z_2^r\times\Z_M$ has at most one elementary divisor larger than $2$.

(b) The elementary divisors of $\Z_4\times\Z_{28}$ are $4,4,7$, so a decomposition $G_1\times G_2$ into
nontrivial factors is, up to isomorphism and order, $\Z_4\times\Z_{28}$ or $\Z_7\times\Z_4^2$. By
Theorem~\ref{thm:main}, a UMS family in a group of order $q$ has at most $\lfloor\log_2q\rfloor+1$ elements, and at
most $\log_2q$ if $q$ is a power of two and the group is not elementary abelian. Hence the largest UMS families in
$\Z_4$, $\Z_{28}$, $\Z_7$ and $\Z_4^2$ have at most $2$, $5$, $3$ and $4$ elements, and gluing produces families
of size at most $2+5-1=6$ or $3+4-1=6$. In a repeated gluing, the last application with two nontrivial factors
is to such a decomposition (applications with a trivial factor only copy a family), so it too gives at most
$6$ elements.
\end{proof}

The family~\eqref{eq:newfamily} is a lift of a glued family. Its difference $(2,1)-(0,1)=(2,0)$ has order $2$, and
Lemma~\ref{lem:quotient} with $h=(2,0)$ maps the other six elements to
$(0,0),(0,1),(0,3),(0,7),(0,15),(1,0)$ in $(\Z_4\times\Z_{28})/\langle(2,0)\rangle\cong\Z_2\times\Z_{28}$, the glued
family of size $6$ in the group of order $56$ of Table~\ref{tab:groups}. The same lift one size lower fails: in
$\Z_4\times\Z_{12}$ with $h=(0,1,3,7)$, the vector $d=(4,-2,-1,-1)$ has $d\cdot h=-12\equiv0\pmod{12}$, violating
condition~(ii), in agreement with Table~\ref{tab:groups}.

\subsection{Computation and verification}
Theorems~\ref{thm:n7} and~\ref{thm:moduli} were proved by exhaustive search with two independently written
programs that use different normal forms.

The first uses only translations. Every UMS $7$-set has a translate $\{0,b_1,\dots,b_6\}$ with
$0<b_1<\dots<b_6$ in a fixed integer encoding of $G$, and by heredity all its initial segments have UMS. For a set
$P$ let $K_t(P)$ be the set of sums of the multisets of size $t$ drawn from $P$, and $\sigma(P)$ the sum of $P$.
Looking at the multiplicity of $x$ shows that a UMS set $P$ of size $m$ extended by $x$ keeps UMS if and only if
$x+\sigma(P)\notin K_{m+1}(P)$ and $\sigma(P)-jx\notin K_{m-j}(P)$ for $1\le j\le m$; moreover
$K_t(P\cup\{x\})=K_t(P)\cup\bigl(x+K_{t-1}(P\cup\{x\})\bigr)$. The program \texttt{ums\_n7\_search.py} computes
in this way, for every abelian group $G$ of order $2$ to $125$ and for the $22$ moduli of
Theorem~\ref{thm:moduli}, the numbers $N_k(G)$ of $k$-subsets of $G$ that contain $0$ and have UMS, $k\le7$. These
are $263$ million sets for the groups without a family; the runs took about four and six minutes on four cores.
The program first checks itself against a brute-force evaluation of the definition on small groups, and it
reproduces Table~\ref{tab:groups} and Observation~(c) for $n\le6$.

The second program also uses automorphisms. Let $S$ be a UMS set, let $a,b\in S$ maximise the order of $b-a$, and
let $\psi$ be an automorphism mapping $b-a$ to a fixed representative $r$ of its orbit. Then $\psi(S-a)$ is a UMS
set containing $0$ and $r$ all of whose differences have order at most that of $r$. The certificate
\texttt{n7\_certificates.json} records, for every group of order $65$ to $125$ and every modulus of
Theorem~\ref{thm:moduli} without a family, the automorphisms used, the orbit representatives and the numbers of
such sets of each size; for the groups of order at most $64$ it records the numbers $N_k$. The standalone checker
\texttt{check.py} (Python, standard library only) re-verifies the automorphisms and orbits, recomputes all of
these numbers in about seven minutes with two processes, checks every positive family against all
$\binom{13}{7}=1716$ multiplicity vectors, and checks the lists of groups.

The two computations agree: for each of the $218$ abelian groups of order at most $125$ without a UMS family of
size $7$, the numbers $N_1,\dots,N_7$ of the first program coincide with those in the certificate, which were
computed separately, and both find no valid set of $7$ residues mod $N<124$, as reported in \cite[\S7]{F1}. The
file \texttt{ums\_n7\_results.txt} lists a family for every positive case and the numbers $N_k$ for every negative
one.

\section{Conjectures and open problems}\label{sec:conj}

\begin{conjecture}[odd order]\label{conj:odd}
If $|G|$ is odd and $G$ carries a UMS family of size $n$, then $|G|\ge2^n-1$, with equality for $\Z_{2^n-1}$ and
the powers of two.
\end{conjecture}

Theorem~\ref{thm:odd} proves Conjecture~\ref{conj:odd} for $n\le4$, and Sections~\ref{sec:computations}
and~\ref{sec:n7} verify it for $n\le7$. For odd moduli it strengthens Conjecture~\ref{conj:F}.

\begin{conjecture}[gap]\label{conj:gap}
Let $n\ge3$. If $G\not\cong(\Z_2)^{n-1}$ carries a UMS family of size $n$, then $|G|\ge3\cdot2^{n-2}$.
\end{conjecture}

The bound is attained by $\Z_2^{n-3}\times\Z_6$. Conjecture~\ref{conj:gap} holds for $3\le n\le7$
(Table~\ref{tab:groups}); for $n\le5$ it also follows from the bound of \cite{Sun16z} quoted after
Lemma~\ref{lem:quotient}, since $\min\bigl(3\cdot2^{n-2},2^{n-1}+2(n-1)\bigr)=3\cdot2^{n-2}$ for $n\le5$, and
Hsieh \cite{Hsieh} announces a Lean proof for $n\le6$ together with partial results for all $n$. By the
quotient lemma and Theorem~\ref{thm:main}, a counterexample with $n$ minimal has no two elements whose difference has
order $2$: otherwise passing to $G/\langle h\rangle$ yields a UMS family of size $n-1$ in a group of order
$<3\cdot2^{n-3}$, which by minimality (and, for $n-1=2$, because a group of order $<3$ carrying two distinct
elements is $\Z_2$) is $(\Z_2)^{n-2}$, so $|G|=2^{n-1}$ and Theorem~\ref{thm:main} gives $G\cong(\Z_2)^{n-1}$.

\begin{conjecture}[cyclic Sylow $2$-subgroup]\label{conj:sylow}
If the Sylow $2$-subgroup of $G$ is cyclic and $G$ carries a UMS family of size $n$, then
$|G|\ge2^n-2^{\lfloor\log_2n\rfloor}$.
\end{conjecture}

Conjecture~\ref{conj:sylow} contains Conjecture~\ref{conj:F} and holds for $n\le7$ (Table~\ref{tab:groups}). Both
conjectured bounds $2^n-1$ and $2^n-2^{\lfloor\log_2n\rfloor}$ are about twice the general bound of
Theorem~\ref{thm:main}, so the main open problem is to prove \emph{any} bound of the form
$|G|\ge(1+\varepsilon)2^{n-1}$, with a constant $\varepsilon>0$, for groups with few elements of order two. For
cyclic groups and groups of odd order the bound of \cite{Sun16z} quoted after Corollary~\ref{cor:cyclic} exceeds
$2^{n-1}$ only by a factor $1+O(n^{-3/2})$, and the bound of \cite{Hsieh} only by a factor $1+O(n^{-1/2})$. For
groups of odd order Lemma~\ref{lem:oddclique} achieves a constant
factor for $n\le5$; whether the largest $P$ with $P-P\subseteq\D_n^{(2)}$ has size at least
$(1+\varepsilon)2^{n-1}$ for all $n$ is a natural question.

Finally, Section~\ref{sec:n7} shows that gluing does not account for all small examples: the lifting lemma
(Lemma~\ref{lem:lift}) produces a UMS family of size $7$ in $\Z_4\times\Z_{28}$. It would be interesting to know
which groups of order at most $2^n-2^{\lfloor\log_2n\rfloor}$ carry UMS families for larger $n$, and whether
gluing and lifting together explain all of them.

\section*{Acknowledgment}
This work was developed with the assistance of Anthropic's Claude Opus~5.5. The author takes full responsibility
for the content, verification and correctness of all results presented here.

\section*{Ancillary files}
{\raggedright
\begin{itemize}
\item \texttt{code/groupsearch.py} and \texttt{code/cyc\_scan.py}: the search of Section~\ref{sec:computations}
(Python with \texttt{numba}).
\item \texttt{code/verify\_all.py}: an independent pure-Python check of the sets of Appendix~\ref{app:P5}, of
Proposition~\ref{prop:mersenne} for $n\le10$ and of the gluing constructions behind the rows $n\le6$ of
Table~\ref{tab:groups}; the sets themselves are in \texttt{code/odd\_clique\_n5.json} and
\texttt{code/odd\_clique\_n6.json}.
\item \texttt{n7/ums\_n7\_search.py}: the first program of Section~\ref{sec:n7} (Python with \texttt{numba}), and
\texttt{n7/ums\_n7\_results.txt}: its results, with a UMS family for every positive case.
\item \texttt{n7/n7\_certificates.json} and \texttt{n7/check.py}: the certificate of the second program and its
standalone checker, run as \texttt{python3 check.py n7\_certificates.json}; the checker also verifies every
family for $n=7$ used in Section~\ref{sec:n7}.
\end{itemize}
\par}

\appendix
\section{Packing certificates for $n=5$ and $n=6$}\label{app:P5}
The following $25$ vectors of $A_4\subset\Z^5$ have all pairwise differences in $\D_5\cup2\D_5\cup4\D_5$:
\begin{center}\small
\begin{tabular}{lllll}
$(-2,0,0,0,2)$ & $(0,-2,0,-2,4)$ & $(0,-2,0,0,2)$ & $(0,-2,0,2,0)$ & $(0,-2,2,-2,2)$\\
$(0,-2,2,0,0)$ & $(0,-2,4,-2,0)$ & $(0,0,-2,0,2)$ & $(0,0,0,-2,2)$ & $(0,0,0,0,0)$\\
$(0,0,2,-2,0)$ & $(0,2,0,-2,0)$ & $(1,-1,0,-1,1)$ & $(2,-4,0,0,2)$ & $(2,-2,-2,0,2)$\\
$(2,-2,0,-2,2)$ & $(2,-2,0,0,0)$ & $(2,-2,2,-2,0)$ & $(2,0,-4,0,2)$ & $(2,0,-2,-2,2)$\\
$(2,0,-2,0,0)$ & $(2,0,0,-4,2)$ & $(2,0,0,-2,0)$ & $(2,0,0,0,-2)$ & $(4,-2,0,-2,0)$
\end{tabular}
\end{center}
The following $42$ vectors of $A_5\subset\Z^6$ have all pairwise differences in $\D_6\cup2\D_6$:
\begin{center}\small
\begin{tabular}{lll}
$(-2,1,1,0,0,0)$ & $(-1,0,0,-1,0,2)$ & $(-1,0,0,-1,1,1)$\\
$(-1,0,0,-1,2,0)$ & $(-1,0,0,0,0,1)$ & $(-1,0,0,0,1,0)$\\
$(-1,0,0,1,0,0)$ & $(-1,0,1,-1,0,1)$ & $(-1,0,1,-1,1,0)$\\
$(-1,0,1,0,0,0)$ & $(-1,0,1,0,1,-1)$ & $(-1,0,2,-1,0,0)$\\
$(-1,1,0,-1,0,1)$ & $(-1,1,0,-1,1,0)$ & $(-1,1,0,0,0,0)$\\
$(-1,1,0,0,1,-1)$ & $(-1,1,1,-1,0,0)$ & $(-1,1,1,-1,1,-1)$\\
$(-1,1,1,0,-1,0)$ & $(-1,1,1,0,0,-1)$ & $(-1,2,0,-1,0,0)$\\
$(0,-1,1,0,0,0)$ & $(0,0,0,-1,0,1)$ & $(0,0,0,-1,1,0)$\\
$(0,0,0,0,0,0)$ & $(0,0,0,0,1,-1)$ & $(0,0,1,-1,0,0)$\\
$(0,0,1,-1,1,-1)$ & $(0,0,1,0,-1,0)$ & $(0,0,1,0,0,-1)$\\
$(0,1,-1,0,0,0)$ & $(0,1,0,-1,0,0)$ & $(0,1,0,-1,1,-1)$\\
$(0,1,0,0,-1,0)$ & $(0,1,0,0,0,-1)$ & $(0,1,1,-2,0,0)$\\
$(0,1,1,-1,-1,0)$ & $(0,1,1,-1,0,-1)$ & $(0,1,1,0,-2,0)$\\
$(0,1,1,0,-1,-1)$ & $(0,1,1,0,0,-2)$ & $(1,0,0,-1,0,0)$
\end{tabular}
\end{center}

\end{document}